\documentclass[12pt,reqno]{article}
\usepackage[usenames]{color}
\usepackage{amssymb,amsmath,amsthm}
\usepackage{graphicx}
\usepackage[colorlinks=true,
linkcolor=webgreen,
filecolor=webbrown,
citecolor=webgreen]{hyperref}
\definecolor{webgreen}{rgb}{0,.5,0}
\definecolor{webbrown}{rgb}{.6,0,0}
\usepackage{fullpage}
\usepackage[section]{placeins}

\newcommand{\seqnum}[1]{\href{https://oeis.org/#1}{\rm \underline{#1}}}
\newcommand{\Qt}{\widetilde{Q}}

\theoremstyle{plain}
\newtheorem{theorem}{Theorem}

\newtheorem{lemma}[theorem]{Lemma}
\newtheorem{proposition}[theorem]{Proposition}
\theoremstyle{definition}

\theoremstyle{remark}
\newtheorem{remark}[theorem]{Remark}

\begin{document}

\begin{center}
\vskip 1cm{\LARGE\bf A Regular Cousin of Pinn's Sequence}
\vskip 1cm
\large
Benoit Cloitre\\
ORCID \href{https://orcid.org/0009-0001-6778-153X}{0009-0001-6778-153X}
\end{center}

\vskip .2 in

\begin{abstract}
Pinn's nested recurrence $D(n)=D(D(n-1))+D(n-1-D(n-2))$ is chaotic when it starts from $1,1$. We show that the same recurrence started from $1,2,1$ defines a sequence $R(n)$ for every $n$, that $R(n)/n\to 1/2$, and that $R(n)-n/2$ has the exact order $n/\sqrt{\log n}$, and we compute the limsup and the liminf of $(R(n)/n-1/2)\sqrt{\log_2 n}$. For the last two results we identify the arches of $R(n)-n/2$ with those of Mantovanelli's perturbation of Hofstadter's sequence.
\end{abstract}

\section{Introduction}

In a lecture given in 1988, Conway considered the sequence
\begin{equation}\label{eq:conway}
c(1)=c(2)=1,\qquad c(n)=c(c(n-1))+c(n-c(n-1))\quad (n\ge 3),
\end{equation}
listed as \seqnum{A004001} in the OEIS \cite{OEIS}, and offered a prize for an explicit rate in the convergence $c(n)/n\to 1/2$. Mallows answered the challenge \cite{Mal}, and Kubo and Vakil gave a detailed description of the sequence \cite{KV}. The differences $c(n+1)-c(n)$ are $0$ or $1$, and the fluctuations of $c(n)-n/2$ have size $n/\sqrt{\log n}$.

Hofstadter's sequence \cite{Hof}
\[
Q(1)=Q(2)=1,\qquad Q(n)=Q(n-Q(n-1))+Q(n-Q(n-2))\quad (n\ge 3),
\]
listed as \seqnum{A005185}, behaves differently. Its values fluctuate chaotically around $n/2$ \cite{PinnQ}, and it is not known whether $Q(n)$ is defined for every $n$. Mantovanelli studied the parity perturbation
\[
\Qt(1)=\Qt(2)=1,\qquad \Qt(n)=\Qt(n-\Qt(n-1))+\Qt(n-\Qt(n-2))+(-1)^n\quad (n\ge 3),
\]
listed as \seqnum{A394051}, whose behaviour is regular \cite{Mant1}. The author proved that $\Qt$ is defined for every $n$ and that $\Qt(n)=n/2+O(n/\sqrt{\log n})$ \cite{Clo1}, and Mantovanelli found a whole family of such sequences whose arches have Gaussian profiles \cite{Mant2}. The same perturbation of Conway's recurrence gives a sequence asymptotic to $\psi^{-3}n$, where $\psi^3=\psi^2+1$ \cite{Clo2}.

Pinn \cite{Pinn} studied a recurrence that sits between the two previous ones,
\begin{equation}\label{eq:pinn}
D(1)=D(2)=1,\qquad D(n)=D(D(n-1))+D(n-1-D(n-2))\quad (n\ge 3),
\end{equation}
listed as \seqnum{A055748}. The first term on the right is Conway's, and the second one has the lag of $Q$. Pinn called $D$ a chaotic cousin of Conway's sequence. Its values are organized in generations between consecutive powers of $2$, but inside each generation they fluctuate chaotically. Whether $D(n)$ is defined for every $n$ and whether $D(n)/n\to 1/2$ are open questions. Pinn also observed that the amount of chaos depends on the initial data. If the first generations are taken from Conway's sequence and the recurrence \eqref{eq:pinn} is used afterwards, the fluctuations decrease as the number of borrowed generations grows \cite[Section 2]{Pinn}.

In this paper we keep Pinn's recurrence and change only the initial word. Let
\begin{equation}\label{eq:R}
R(1)=1,\ R(2)=2,\ R(3)=1,\qquad R(n)=R(R(n-1))+R(n-1-R(n-2))\quad (n\ge 4).
\end{equation}
The first values of $R$ are given in Table~\ref{tab:R}.

\begin{table}[ht]
\centering
\begin{tabular}{r|rrrrrrrrrrrrrrr}
$n$ & 1 & 2 & 3 & 4 & 5 & 6 & 7 & 8 & 9 & 10 & 11 & 12 & 13 & 14 & 15 \\
\hline
$R(n)$ & 1 & 2 & 1 & 2 & 3 & 2 & 3 & 4 & 5 & 6 & 5 & 6 & 5 & 6 & 7 \\
\multicolumn{16}{c}{}\\[-1.5ex]
$n$ & 16 & 17 & 18 & 19 & 20 & 21 & 22 & 23 & 24 & 25 & 26 & 27 & 28 & 29 & 30 \\
\hline
$R(n)$ & 8 & 9 & 10 & 11 & 10 & 11 & 10 & 11 & 10 & 11 & 12 & 13 & 12 & 13 & 14 \\
\end{tabular}
\caption{The first values of $R$.}\label{tab:R}
\end{table}

\begin{figure}[t]
\centering
\includegraphics[width=\textwidth]{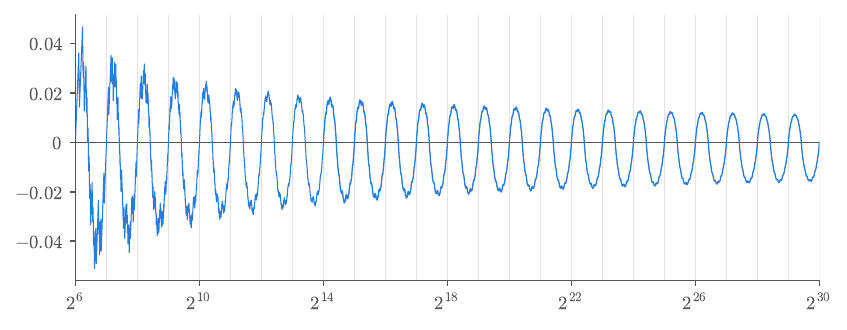}
\caption{The difference $R(n)/n-1/2$ for $2^6\le n\le 2^{30}$, with $n$ on a logarithmic scale. Beyond $2^{14}$ the plot shows, for each small interval of $\log_2 n$, the range of these values.}\label{fig:ratio}
\end{figure}

With this initial word of length three the chaos disappears, as Figure~\ref{fig:ratio} shows. In this sense $R$ is to $D$ what $\Qt$ is to $Q$, except that here the recurrence itself is not modified. Our main result is the following.

\begin{theorem}\label{thm:main}
\begin{itemize}
\item[(i)] The sequence $R$ is defined for every $n\ge 1$, and $R(n)/n\to 1/2$.
\item[(ii)] For every $K\ge 3$ one has
\[
\max_{2^K\le n\le 2^{K+1}}\bigl(2R(n)-n\bigr)=M(K)\qquad\text{and}\qquad\min_{2^K\le n\le 2^{K+1}}\bigl(2R(n)-n\bigr)=-M(K+1),
\]
where $M(K)=2+\sum_{j=1}^{(K-3)/2}\binom{2j}{j}$ when $K$ is odd and $M(K)=2M(K-1)-1$ when $K$ is even.
\item[(iii)] One has $R(n)=n/2+O(n/\sqrt{\log n})$, and the error is not $o(n/\sqrt{\log n})$.
\item[(iv)] One has
\begin{align*}
\limsup_{n\to\infty}\Bigl(\frac{R(n)}{n}-\frac12\Bigr)\sqrt{\log_2 n}&=\frac{z_+}{2},\\
\liminf_{n\to\infty}\Bigl(\frac{R(n)}{n}-\frac12\Bigr)\sqrt{\log_2 n}&=-\frac{z_-}{2},
\end{align*}
where $z_+$ and $z_-$ are the positive solutions of $z\bigl(3+\Phi(-z)\bigr)=\varphi(z)$ and $z\bigl(2+\Phi(-z)\bigr)=\varphi(z)$, and $\varphi$ and $\Phi$ are the density and the distribution function of the standard normal law.
\end{itemize}
\end{theorem}

The first values of $M(K)$ are $2,3,4,7,10,19,30,59,100$, and $M(K)\sim 2^K/(3\sqrt{2\pi K})$. When $K$ is odd, $M(K)-1$ is the sum of the central binomial coefficients $\binom{2j}{j}$ for $0\le j\le (K-3)/2$, listed as \seqnum{A006134}. Numerically $z_+/2=0.0573664\ldots$ and $z_-/2=0.0808287\ldots$. For $\Qt$ the limsup and the liminf of the same normalized error are $\pm z_*/2$, with $z_*\bigl(1+\Phi(-z_*)\bigr)=\varphi(z_*)$ and $z_*/2=0.1380149\ldots$ \cite[Theorem 1.1(iv)]{Clo1}, and Mantovanelli determines the analogous constants for his odd-arch family \cite{Mant2}. The proof of part (i) is independent of \cite{Clo1}, while parts (ii) to (iv) rest on the description of $\Qt$ given there, because the arches of $R$ turn out to be those of $\Qt$. Part (iv) also uses the uniform Gaussian profile of these arches, proved in \cite{Clo1} and by Mantovanelli \cite{Mant2}.

The proof of (i) rests on two exact properties of $R$, which we state as propositions. The first one is local.

\begin{proposition}\label{prop:structure}
For $n\ge 2$ one has $R(n)-R(n-1)\in\{-1,1\}$, and for $n\ge 1$ one has $R(n+2)-R(n)\in\{0,2\}$.
\end{proposition}

Thus $R(n)\equiv n \pmod 2$, and the two bisections $a(m)=R(2m)/2$ and $b(m)=(R(2m+1)-1)/2$ are slow sequences, with differences $0$ or $1$ like Conway's sequence. Each bisection drives the other through a rule of Conway type. Proposition~\ref{prop:structure} implies that $R(n)$ is defined for every $n$, and we prove it by an induction on $n$ over a finite set of local configurations, which we check by computer. The second property describes $R$ near the powers of $2$.

\begin{proposition}\label{prop:pinch}
For every $K\ge 2$ and every $j$ with $|j|\le K-1$ one has $R(2^K+j)=2^{K-1}+j$.
\end{proposition}

The proof of Proposition~\ref{prop:pinch} is an induction on $K$. The values around $2^{K+1}$ are forced by a few values around $2^K$, because the slowness of the bisections makes the equation that locates the reading points monotone. Part (i) of Theorem~\ref{thm:main} then follows from a maximum principle for the error $E(n)=2R(n)-n$. If $E(n)$ is close to its upper limit $\ell n$ with $\ell>0$, the same holds at the two points $R(n-1)$ and $n-1-R(n-2)$ where the recurrence reads, and these points lie near $n(1+\ell)/2$ and $n(1-\ell)/2$. Iterating this produces such a point close to a power of $2$, where Proposition~\ref{prop:pinch} makes $E$ small.

For (ii) we use the shape of the error, which Figure~\ref{fig:ratio} shows. It vanishes at every power of $2$ and changes sign there with slope $1$. We prove that it is antisymmetric around $2^K$ up to distance $J(K)+K-2$, where $J(K)=(2^K-(-1)^K)/3$ is the Jacobsthal number \seqnum{A001045}, and that it changes sign again with slope $-1$ at $J(K+2)$. Each octave thus splits at $J(K+2)$ into a positive arch and a negative arch, and the negative arch is the mirror image of the positive arch of the next octave. The positive arches are encoded by binary words generated by two exact interleavings. We show that these words are, after the exchange of the letters $0$ and $1$, the words that encode the arches of $\Qt$ in \cite{Clo1}. The heights of the arches then follow from the binomial amplitudes found there. The uniform Gaussian profile of these words, proved in \cite{Clo1} and by Mantovanelli \cite{Mant2}, gives the shape of the arches and part (iv).

Section~\ref{sec:bisections} sets up the notation and the rules that couple the two bisections. Section~\ref{sec:structure} proves Proposition~\ref{prop:structure}, Section~\ref{sec:powers} proves Proposition~\ref{prop:pinch} and Section~\ref{sec:limit} proves part (i) of Theorem~\ref{thm:main}. Section~\ref{sec:arches} proves a parity law for the steps $-1$ and the two symmetries of the arches, and shows that the arches are generated by two exact interleavings. Section~\ref{sec:heights} identifies them with the arches of $\Qt$, proves parts (ii) and (iii) of Theorem~\ref{thm:main}, and derives the Gaussian profile of the arches and part (iv). Section~\ref{sec:pinn} compares $R$ with Pinn's sequence.

\section{The two bisections}\label{sec:bisections}

We write $s(n)=R(n)-R(n-1)$ for the steps and $E(n)=2R(n)-n$ for the error. Under the conclusion of Proposition~\ref{prop:structure} the error moves by $E(n)-E(n-1)=2s(n)-1\in\{1,-3\}$. A step $s(n)=-1$ is always followed by $s(n+1)=1$, because $s(n)+s(n+1)=R(n+1)-R(n-1)$ lies in $\{0,2\}$. Since $R(1)=1$ and every step is odd, $R(n)\equiv n\pmod 2$.

The recurrence reads $R$ at the points $u(n)=R(n-1)$ and $p(n)=n-1-R(n-2)$, whose sum is $u(n)+p(n)=n-1+s(n-1)$. Writing $R=(m+E)/2$ at the three points $n$, $u(n)$ and $p(n)$ turns the recurrence into
\begin{equation}\label{eq:Eadd}
E(n)=E(u(n))+E(p(n))+s(n-1)-1 .
\end{equation}

We call $a(m)=R(2m)/2$ for $m\ge 1$ and $b(m)=(R(2m+1)-1)/2$ for $m\ge 0$ the even and the odd bisection of $R$. They are integers, with $b(0)=0$, and Table~\ref{tab:ab} gives their first values.

\begin{table}[ht]
\centering
\begin{tabular}{r|rrrrrrrrrrrrrrr}
$m$ & 1 & 2 & 3 & 4 & 5 & 6 & 7 & 8 & 9 & 10 & 11 & 12 & 13 & 14 & 15 \\
\hline
$a(m)$ & 1 & 1 & 1 & 2 & 3 & 3 & 3 & 4 & 5 & 5 & 5 & 5 & 6 & 6 & 7 \\
$b(m)$ & 0 & 1 & 1 & 2 & 2 & 2 & 3 & 4 & 5 & 5 & 5 & 5 & 6 & 6 & 7 \\
\multicolumn{16}{c}{}\\[-1.5ex]
$m$ & 16 & 17 & 18 & 19 & 20 & 21 & 22 & 23 & 24 & 25 & 26 & 27 & 28 & 29 & 30 \\
\hline
$a(m)$ & 8 & 9 & 10 & 10 & 11 & 11 & 11 & 11 & 11 & 12 & 12 & 12 & 13 & 14 & 14 \\
$b(m)$ & 8 & 9 & 9 & 10 & 10 & 10 & 10 & 10 & 11 & 11 & 11 & 12 & 13 & 13 & 14 \\
\end{tabular}
\caption{The first values of the bisections $a(m)=R(2m)/2$ and $b(m)=(R(2m+1)-1)/2$.}\label{tab:ab}
\end{table}

By Proposition~\ref{prop:structure} they are nondecreasing with steps $0$ or $1$, and the steps $\pm 1$ of $R$ give
\begin{equation}\label{eq:interleave}
a(m)-b(m)\in\{0,1\},\qquad a(m)-b(m-1)\in\{0,1\}.
\end{equation}
Since $R(2m-1)=2b(m-1)+1$ and $2m-1-R(2m-2)=2(m-1-a(m-1))+1$, the recurrence at $n=2m$ is a rule for $a$ that reads $b$ twice. In the same way, $R(2m)=2a(m)$ and $2m-R(2m-1)=2(m-1-b(m-1))+1$ turn the recurrence at $n=2m+1$ into a rule for $b$. For $m\ge 2$ we obtain
\begin{align}
a(m)&=1+b(b(m-1))+b(m-1-a(m-1)),\label{eq:arec}\\
b(m)&=a(a(m))+b(m-1-b(m-1)).\label{eq:brec}
\end{align}
The two reading points of \eqref{eq:arec} add up to $m-1$ or $m-2$, and those of \eqref{eq:brec} add up to $m-1$ or $m$. This is the shape of Conway's rule \eqref{eq:conway}, whose reading points add up to $n$. We also use the heights $h_a(m)=2a(m)-m$ and $h_b(m)=2b(m)-m$, whose steps are $\pm 1$.

\section{Proof of Proposition~\ref{prop:structure}}\label{sec:structure}

Let $w(m)=(R(m+2)-R(m))/2$, so that Proposition~\ref{prop:structure} says that $s(n)$ is $\pm 1$ and that $w(m)$ is $0$ or $1$. The reading points move by $u(n+1)=u(n)+s(n)$ and $p(n+1)=p(n)+1-s(n-1)$, so that $u(n+2)-u(n)=2w(n-1)$ and $p(n+2)-p(n)=2-2w(n-2)$. When $w(n-1)$ and $w(n-2)$ are $0$ or $1$, the difference of the recurrences at $n+2$ and at $n$ is therefore
\begin{equation}\label{eq:wrule}
w(n)=w(n-1)\,w(u(n))+\bigl(1-w(n-2)\bigr)\,w(p(n)),
\end{equation}
and the next step is $s(n+2)=2w(n)-s(n+1)$. The steps around $n$, around $u(n)$ and around $p(n)$ thus determine the next step, and we follow these three groups of steps together.

The state at time $n$ is the triple of words $s(n-6)\cdots s(n+1)$, $s(u-2)\cdots s(u+3)$ and $s(p-2)\cdots s(p+3)$, where $u=u(n)$ and $p=p(n)$. Its first word gives $w(n-1)$ and $w(n-2)$, the two others give $w(u)$ and $w(p)$, and \eqref{eq:wrule} gives $s(n+2)$, hence the first word of the state at time $n+1$. The point $u$ moves by one unit, and its new word needs one more step, $s(u+4)$ or $s(u-3)$. The point $p$ either stays or moves by two units, and in the second case its new word needs $s(p+4)$ and $s(p+5)$. These steps lie inside the first word of the state at time $u+3$ or at time $p+4$, which are earlier times. We therefore let them take every value for which the extended word of the reading point is a factor of the first word of some state already obtained. This defines a set of successors for each state, and it contains the true state at time $n+1$ provided the true states at the earlier times have already been obtained.

The $88$ states that occur for $64\le n<2000$ generate in this way a set of $416$ states that is closed under the successor operation. In none of these states does \eqref{eq:wrule} give $w(n)=2$ or a step $s(n+2)$ outside $\{-1,1\}$. By induction on $n$, the true state at every time $n\ge 64$ belongs to this closed set, and Proposition~\ref{prop:structure} follows for $n\ge 64$. For smaller $n$ it is checked directly. Along the way $R$ is well defined, since $1\le R(m)\le m-2$ for $m\ge 3$ keeps both reading points between $1$ and $n-1$. The computation takes a fraction of a second with a short Python program, which is available from the author.

The same closed set gives a second rule, which runs the recurrence backwards.

\begin{proposition}\label{prop:inverse}
For $m\ge 4$ one has $R(m)=R(R(m+1))+R(m+1-R(m+2))$.
\end{proposition}

\begin{proof}
The recurrence at $m+2$ gives $R(m+2)=R(R(m+1))+R(m+1-R(m))$. Subtracting, the proposition says that $R(m+2)-R(m)=R(x)-R(x-R(m+2)+R(m))$ with $x=m+1-R(m)$. This is clear when $R(m+2)=R(m)$. When $R(m+2)=R(m)+2$ it says that $w(q)=1$ for $q=m-1-R(m)$. At time $n=m+2$ the point $q$ is $p(n)-2$, so that $w(m)$ is read on the first word of the state and $w(q)$ on its third word. The implication from $w(m)=1$ to $w(q)=1$ holds in each of the $416$ states, hence for $m\ge 62$, and it is checked directly for $4\le m<62$.
\end{proof}

\section{Powers of two}\label{sec:powers}

The induction behind Proposition~\ref{prop:pinch} rests on the following lemma, which forces the values at $2^{K+1}$ from a few values at $2^K$.

\begin{lemma}\label{lem:fit}
Let $K\ge 2$ and suppose that $R(2^K+j)=2^{K-1}+j$ for $|j|\le 5$. Then $R(2^{K+1}+j)=2^K+j$ for $-2\le j\le 1$.
\end{lemma}

\begin{proof}
Put $L=2^{K-1}$ and $M=2^K$. The hypothesis says that $h_b(L+t)=t$ for $-3\le t\le 2$ and $h_a(L+t)=t$ for $t\in\{-1,0\}$, and the conclusion concerns $a(M-1)$, $b(M-1)$, $a(M)$ and $b(M)$. Let $x=b(M-1)$, $\delta=a(M-1)-b(M-1)$ and $\tau=a(M)-a(M-1)$. Both $\delta$ and $\tau$ lie in $\{0,1\}$, and $\delta+\tau=a(M)-b(M-1)\le 1$ by \eqref{eq:interleave}. Writing $b=(m+h_b)/2$ in \eqref{eq:arec} at $m=M$ gives
\[
G(x)=M+1-3\delta-2\tau,\qquad\text{where } G(y)=2y-h_b(y)-h_b(M-1-\delta-y).
\]
When $y$ increases by $1$ the term $2y$ increases by $2$ and each value of $h_b$ moves by $1$, so $G$ is nondecreasing. For $y=L+w$ with $-3\le w\le 1$ both arguments of $h_b$ lie in $[L-3,L+2]$, and the hypothesis gives $G(L+w)=M+1+\delta+2w$. Hence $G(y)\le M-5+\delta$ for $y\le L-3$ and $G(y)\ge M+3+\delta$ for $y\ge L+1$. Both bounds miss the right side $M+1-3\delta-2\tau$, which lies between $M-2$ and $M+1$. Therefore $x=L+w$ with $-2\le w\le 0$, and comparing the two values of $G(x)$ gives $w=-2\delta-\tau$.

It remains to choose between $(\delta,\tau)=(0,0)$, $(0,1)$ and $(1,0)$, and for this we use \eqref{eq:brec} at $m=M$, which reads $b(M)=a(x+\delta+\tau)+b(M-1-x)$. Here $x+\delta+\tau=L-\delta$ and $M-1-x=L-1+2\delta+\tau$ are points where the hypothesis applies, and we find $b(M)=L-1+\delta+\tau$. As $b(M)-b(M-1)=b(M)-x=3\delta+2\tau-1$ must be $0$ or $1$, only $(\delta,\tau)=(0,1)$ remains. Thus $a(M-1)=b(M-1)=L-1$ and $a(M)=b(M)=L$, which is the claim.
\end{proof}

\begin{proof}[Proof of Proposition~\ref{prop:pinch}]
For $K\le 6$ the statement is checked directly. Assume that it holds for some $K\ge 6$. Lemma~\ref{lem:fit} gives $R(2^{K+1}+j)=2^K+j$ for $-2\le j\le 1$. For $2\le t\le K$, if the formula holds at $2^{K+1}+t-1$ and at $2^{K+1}+t-2$, the recurrence reads $R$ at $2^K+t-1$ and at $2^{K+1}+t-1-(2^K+t-2)=2^K+1$, and gives $R(2^{K+1}+t)=2^{K-1}+t-1+2^{K-1}+1=2^K+t$. On the left of $2^{K+1}$ we use Proposition~\ref{prop:inverse}. For $3\le d\le K$, if the formula holds at $2^{K+1}-d+1$ and at $2^{K+1}-d+2$, the backward rule at $m=2^{K+1}-d$ reads $R$ at $2^K-d+1$ and at $2^{K+1}-d+1-(2^K-d+2)=2^K-1$, and gives $R(2^{K+1}-d)=2^{K-1}-d+1+2^{K-1}-1=2^K-d$. This proves the statement for $K+1$.
\end{proof}

\begin{remark}
The same two computations, applied at distance $K+1$, show that the values $R(2^K+K)=2^{K-1}+K-2$ and $R(2^K-K)=2^{K-1}-K+2$ pass from one level to the next. So the range $|j|\le K-1$ in Proposition~\ref{prop:pinch} is optimal.
\end{remark}

\section{Proof of Theorem~\ref{thm:main}(i)}\label{sec:limit}

By Proposition~\ref{prop:structure} the sequence $R$ is defined for every $n$, and we have to show that $E(n)/n\to 0$. Proposition~\ref{prop:pinch} gives $E(2^K)=0$ for $K\ge 2$. From there the error moves by steps $1$ and $-3$ and never makes two steps $-3$ in a row, so a stretch of $d$ steps changes $E$ by at least $-d-2$ and at most $d$. Hence
\begin{equation}\label{eq:cage}
|E(n)|\le |n-2^K|+2\qquad (n\ge 1,\ K\ge 2),
\end{equation}
and in particular $|E(n)|\le n/3+2$. It follows that $u(n)$ and $p(n)$ are at least $n/4$ for $n\ge 16$.

Let $\ell=\limsup E(n)/n$, so that $\ell\le 1/3$, and suppose that $\ell>0$. Fix $\eta>0$, to be chosen small in terms of $\ell$, and $N$ such that $E(m)\le (\ell+\eta)m$ for $m\ge N$. Let $n\ge 4N$ with $E(n)\ge(\ell-\delta)n$ for some $\delta\ge 0$, and write $u=u(n)$ and $p=p(n)$. Since $u+p\le n$ and $s(n-1)-1\le 0$, \eqref{eq:Eadd} gives
\[
E(u)\ge E(n)-E(p)\ge (\ell-\delta)n-(\ell+\eta)(n-u),
\]
that is $E(u)/u\ge \ell+\eta-(\delta+\eta)n/u\ge \ell-4(\delta+\eta)$, and the same bound holds for $p$. Moreover $u=(n-1+E(n-1))/2$ and $p=(n-E(n-2))/2$ differ from $n(1+E(n)/n)/2$ and $n(1-E(n)/n)/2$ by at most $3$, so that
\begin{align*}
\log_2 u&=\log_2 n-1+\log_2\bigl(1+E(n)/n\bigr)+O(1/n),\\
\log_2 p&=\log_2 n-1+\log_2\bigl(1-E(n)/n\bigr)+O(1/n).
\end{align*}

Choose a large $n_0$ with $E(n_0)\ge(\ell-\eta)n_0$ and consider the binary tree with root $n_0$ in which the children of a vertex $n$ are $u(n)$ and $p(n)$. Let $i_0$ be the least integer with $i_0\Delta\ge 3$, where $\Delta=\log_2((1+\ell)/(1-\ell))$, and take $n_0\ge 4^{i_0+2}N$. By induction a vertex $m$ at depth $i\le i_0+1$ satisfies $E(m)\ge(\ell-\delta_i)m$ with $\delta_i=8^i\eta$. If the path from the root to $m$ goes $k$ times to a point $u$ and $i-k$ times to a point $p$, the previous formulas show that $\log_2 m$ lies within $\rho_i=C8^i\eta$ of
\[
\lambda_{i,k}=\log_2 n_0-i+k\log_2(1+\ell)+(i-k)\log_2(1-\ell),
\]
where $C$ is an absolute constant, provided $\eta$ is small and $n_0$ is large.

On the other hand \eqref{eq:cage} keeps such a vertex away from the powers of $2$. If $2^K\le m$ then $(\ell-\delta_i)m\le m-2^K+2$, and if $m\le 2^K$ then $(\ell-\delta_i)m\le 2^K-m+2$. Enlarging $C$ if necessary, it follows that for every integer $K$ the number $\log_2 m$ avoids the interval $I_K$ from $K-\log_2(1+\ell)+\rho_{i_0+1}$ to $K+\log_2(1/(1-\ell))-\rho_{i_0+1}$, for all vertices of depth at most $i_0+1$. Note that $I_{K+1}=I_K+1$.

The points $\lambda_{i_0,k}$ with $0\le k\le i_0$ form an arithmetic progression of difference $\Delta$, and $\lambda_{i_0+1,k}+1=\lambda_{i_0,k-1}+\log_2(1+\ell)$. So the points $\lambda_{i_0,k}$ and $\lambda_{i_0+1,k}+1$ together cut the interval $[\lambda_{i_0,0},\lambda_{i_0,i_0}]$, of length at least $3$, into pieces of lengths $\log_2(1+\ell)$ and $\log_2(1/(1-\ell))$. This interval contains some $I_K$, whose length $\Delta-2\rho_{i_0+1}$ exceeds $\log_2(1/(1-\ell))+2\rho_{i_0+1}$ once $4\rho_{i_0+1}<\log_2(1+\ell)$. Then $I_K$ contains one of these points at distance more than $\rho_{i_0+1}$ from its ends, and the corresponding vertex $m$ has $\log_2 m\in I_K$ or $\log_2 m\in I_{K-1}$, a contradiction. Therefore $\limsup E(n)/n\le 0$.

The same argument, with the roles of $u$ and $p$ exchanged and the inequalities reversed, shows that $\liminf E(n)/n\ge 0$. The term $s(n-1)-1$ in \eqref{eq:Eadd} now has the wrong sign, but it is bounded and only adds $O(1/n)$ to the estimates. This proves part (i) of Theorem~\ref{thm:main}.

\section{The arches}\label{sec:arches}

By Proposition~\ref{prop:pinch} the error satisfies $E(2^K+j)=j$ for $|j|\le K-1$. In this section we locate the steps $-1$ inside an octave, we prove two symmetries of the arches of $E$, and we show that the arches are generated by two exact interleavings of binary words.

\begin{proposition}\label{prop:parity}
Let $K\ge 1$ and $2^K<n\le 2^{K+1}$. If $R(n)-R(n-1)=-1$ then $n\equiv K\pmod 2$. For $K\ge 2$ the octave $2^K<n\le 2^{K+1}$ contains exactly $2^{K-2}$ such steps.
\end{proposition}

\begin{proof}
The number $n-R(n)$ grows by $2$ at each step $-1$ and stays constant at each step $1$. By Proposition~\ref{prop:pinch} it equals $2^{K-1}$ at $n=2^K$ and $2^K$ at $n=2^{K+1}$, which gives the number of steps $-1$ in the octave.

For the parity we argue by induction on $n$, the values $n\le 16$ being checked directly. Let $K\ge 4$, let $2^K<n\le 2^{K+1}$ with $n\not\equiv K\pmod 2$, and assume the statement for smaller values of $n$. If $n\le 2^K+K-1$ then $s(n)=1$ by Proposition~\ref{prop:pinch}. Otherwise $n-2$ lies in the same octave as $n$ and has the same parity, so that $s(n-2)=1$ and the reading point $p(n)=p(n-1)+1-s(n-2)$ does not move. If $s(n-1)=-1$ then $s(n)=1$, since two steps $-1$ never follow each other. If $s(n-1)=1$ then $u(n)=u(n-1)+1$, and the recurrence gives $s(n)=R(u(n))-R(u(n)-1)=s(u(n))$. The point $u(n)=R(n-1)$ has the parity of $n-1$, which is the parity of $K$, and it lies in the octave of $K-1$. Indeed $E(2^K+K-1)=K-1$ and $E(2^{K+1}-K)=-K$ by Proposition~\ref{prop:pinch}, and a stretch of $d$ steps changes $E$ by at least $-d-2$ and at most $d$, as in Section~\ref{sec:limit}. Hence $R(m)\ge 2^{K-1}+K-2$ for $m\ge 2^K+K-1$ and $R(m)\le 2^K-K+1$ for $m\le 2^{K+1}-K$, and together with Proposition~\ref{prop:pinch} near $2^{K+1}$ this gives $2^{K-1}<u(n)\le 2^K$. The induction hypothesis then gives $s(u(n))=1$.
\end{proof}

\begin{remark}
Inside an octave Proposition~\ref{prop:parity} merges the two bisections. When $K$ is even it gives $b(m)=a(m)$ for $2^{K-1}\le m<2^K$, and \eqref{eq:arec} becomes $a(m)=1+b(x)+b(m-1-x)$ with $x=a(m-1)$, a rule of Conway's form whose reading points add up to $m-1$. When $K$ is odd the same happens with \eqref{eq:brec}, whose reading points then add up to $m$.
\end{remark}

The second result describes $R$ around the powers of $2$ and around the Jacobsthal points.

\begin{proposition}\label{prop:sym}
For every $K\ge 3$ one has
\begin{align}
R(2^K+t)+R(2^K-t)&=2^K &&(|t|\le J(K)+K-2),\label{eq:refl}\\
R(J(K+2)+t)&=\bigl(J(K+2)+(-1)^{K+t}\bigr)/2 &&(-K+1\le t\le K).\label{eq:jac}
\end{align}
\end{proposition}

In terms of the error, \eqref{eq:refl} says that $E(2^K+t)=-E(2^K-t)$ and \eqref{eq:jac} says that $E(J(K+2)+t)=-t+(-1)^{K+t}$. So the error crosses zero with slope $1$ at $2^K$, and with slope $-1$ at $J(K+2)$, where it oscillates by one unit around the line $-t$. Computations up to $2^{30}$ show that both ranges are optimal.

\begin{proof}
We argue by induction on $K$. The case $K=3$ is checked directly, so let $K\ge 4$ and assume the proposition for $K-1$. Write $P=J(K+1)$ and recall that $J(K+2)=2^K+J(K)$, $2^K-J(K)=P$ and $2^{K-1}-J(K)=J(K-1)$. By \eqref{eq:jac} for $K-1$, the values of $R$ at $P+3-K$ and at $P+4-K$ are $(P+1)/2$ and $(P-1)/2$.

We prove \eqref{eq:refl} by induction on $t\ge 0$, Proposition~\ref{prop:pinch} giving it for $t\le 1$. Let $2\le t\le J(K)+K-2$ and assume it for smaller values of $t$. The recurrence at $2^K+t$ reads $R$ at $x=R(2^K+t-1)$ and at $y=2^K+t-1-R(2^K+t-2)$. Proposition~\ref{prop:inverse} at $m=2^K-t$ reads $R$ at $R(2^K-t+1)$ and at $2^K-t+1-R(2^K-t+2)$, and the induction hypothesis turns these two points into $2^K-x$ and $2^K-y$. If $|x-2^{K-1}|$ and $|y-2^{K-1}|$ are at most $J(K-1)+K-3$, then \eqref{eq:refl} for $K-1$ gives
\[
R(2^K-t)=R(2^K-x)+R(2^K-y)=2^K-R(x)-R(y)=2^K-R(2^K+t).
\]
It remains to bound these two distances. The induction hypothesis gives $x-2^{K-1}=2^{K-1}-R(m)$ with $m=2^K+1-t$, and $y-2^{K-1}=2^{K-1}+1-(m'-R(m'))$ with $m'=2^K+2-t$, where $P+3-K\le m<m'\le 2^K$. On the one hand $R(m)\le 2^{K-1}+1$ by \eqref{eq:cage}, and $R(m)\ge (P-1)/2$ because $R(m)$ is at least the value of $R$ at the one of $P+3-K$ and $P+4-K$ that has the parity of $m$. As $2^{K-1}-(P-1)/2\le J(K-1)+1$, this gives $-1\le x-2^{K-1}\le J(K-1)+1$, and $J(K-1)+1\le J(K-1)+K-3$ since $K\ge 4$. On the other hand $m'-R(m')$ is nondecreasing, so that it lies between its value $(P+1)/2+4-K$ at $P+4-K$ and its value $2^{K-1}$ at $2^K$. As $2^{K-1}-(P+1)/2\le J(K-1)$, this gives $1\le y-2^{K-1}\le J(K-1)+K-3$, and \eqref{eq:refl} is proved.

For $-K+1\le t\le K-2$ we apply \eqref{eq:refl} at $2^K+J(K)+t=J(K+2)+t$. It gives $R(J(K+2)+t)=2^K-R(P-t)$, and \eqref{eq:jac} for $K-1$ gives $R(P-t)=(P+(-1)^{K-1-t})/2$. Since $2^{K+1}-P=J(K+2)$, this is \eqref{eq:jac} at $t$. For $t=K-1$ and $t=K$ we use the recurrence at $J(K+2)+t$. By \eqref{eq:jac} at $t-1$ and $t-2$, and since $J(K+2)=2P-(-1)^K$, it reads $R$ at $u=R(J(K+2)+t-1)$ and at $u+t-1$, where $u=P$ for $t$ odd and $u=P-(-1)^K$ for $t$ even. Both points lie in the range of \eqref{eq:jac} for $K-1$, and adding the two values given there yields $R(J(K+2)+t)=P-(-1)^K$ for $t$ odd and $R(J(K+2)+t)=P$ for $t$ even, which is \eqref{eq:jac}.
\end{proof}

By \eqref{eq:refl} at $K+1$, the piece $[J(K+2),2^{K+1}]$ of the octave is the mirror image of the piece $[2^{K+1},J(K+3)]$ of the next octave. So $R$ is determined by the restrictions of $E$ to the intervals $[2^K,J(K+2)]$, which we call the positive arches, the intervals $[J(K+2),2^{K+1}]$ being the negative arches. We show in Section~\ref{sec:heights} that $E\ge -1$ on every positive arch, hence $E\le 1$ on every negative arch.

To describe the positive arches we encode them by binary words. By Proposition~\ref{prop:parity} the octave of $K$ is governed by a single bisection, namely $f_K=a$ when $K$ is even and $f_K=b$ when $K$ is odd. Let $P_K$ be the word formed by the steps $f_K(m+1)-f_K(m)$ for $2^{K-1}\le m<(J(K+2)+1)/2$, and let $h_K(t)$ be the number of letters $1$ minus the number of letters $0$ among its first $t$ letters. The parity law gives $E(2^K+2t)=2h_K(t)$ and $E(2^K+2t+1)=2h_K(t)+1$ when $K$ is even, and $E(2^K+2t+1)=2h_K(t)+1$ and $E(2^K+2t+2)=2h_K(t)+2$ when $K$ is odd. The first words are $P_4=100$, $P_5=101000$ and $P_6=11011001000$.

For binary words $X$ and $Y$ and a letter $c$, we write $Z=I(X,Y,c)$ when $Z$ is a shuffle of $X$ and $Y$ in which each letter $Z_t$ is taken from $X$ when $Z_{t-1}=0$ and from $Y$ when $Z_{t-1}=1$, with the convention $Z_0=c$. Such a shuffle is unique when it exists. This is the exact interleaving of binary words that governs $\Qt$ in \cite[Definition 2.3]{Clo1}, and heights add along it, in the sense that $h_Z(t)=h_X(i)+h_Y(j)$, where $i$ and $j$ are the numbers of letters of $X$ and of $Y$ among $Z_1\cdots Z_t$.

\begin{proposition}\label{prop:interleave}
For $K\ge 5$ one has $P_K=I(P_{K-1},P_{K-1},1)$ when $K$ is odd and $P_K=I(P'_{K-1},1P'_{K-1},1)$ when $K$ is even, where $P'$ denotes the word $P$ without its last letter.
\end{proposition}

\begin{proof}
Let $K$ be odd, so that $f_K=b$ and $f_{K-1}=a$. Proposition~\ref{prop:parity} gives $a(m)=b(m-1)+1$ for $2^{K-1}<m\le 2^K$, which also holds for $m=2^{K-1}$ by Proposition~\ref{prop:pinch}, and $b(j)=a(j)$ for $2^{K-2}\le j<2^{K-1}$. So \eqref{eq:brec} becomes $b(m)=a(x+1)+b(m-1-x)$ with $x=b(m-1)$. Write $\gamma(m)=b(m+1)-b(m)$, $A(m)=b(m)$ and $B(m)=m-1-b(m)$. Comparing this rule at $m+1$ and at $m$, only one of the two reading points moves, and we get $\gamma(m)=a(A(m)+1)-a(A(m))$ when $\gamma(m-1)=1$ and $\gamma(m)=b(B(m)+1)-b(B(m))$ when $\gamma(m-1)=0$. Moreover $A(m)-A(m-1)=\gamma(m-1)$ and $B(m)-B(m-1)=1-\gamma(m-1)$, so that each point moves one letter forward just before each of its readings. As long as $B(m)$ stays in $[2^{K-2},2^{K-1})$, where $b=a$, both points read the steps of $a$ letter after letter, and $P_K$ is the interleaving, in the sense above, of the word read by $B$ and the word read by $A$. At $m=2^{K-1}$ Proposition~\ref{prop:pinch} gives $b(m)=2^{K-2}$ and $b(m-1)=2^{K-2}-1$. So $\gamma(m-1)=1$, the first letter is read by $A$ at $A(m)=2^{K-2}$, and the first reading of $B$ is at $B(m)+1=2^{K-2}$. Both points start at the first letter of $P_{K-1}$. At the end of the arch, \eqref{eq:jac} at $t=0$ gives $R(J(K+2))=(J(K+2)-1)/2$. Since $J(K+2)=2J(K+1)+1$, this gives $A(m)=B(m)=(J(K+1)-1)/2$ for $m=(J(K+2)-1)/2$, and both points stop at the last letter of $P_{K-1}$. This is the first rule.

When $K$ is even, $f_K=a$ and $f_{K-1}=b$. Proposition~\ref{prop:parity} gives $b(m)=a(m)$ for $2^{K-1}\le m<2^K$, so that \eqref{eq:arec} becomes $a(m)=1+b(x)+b(m-1-x)$ with $x=a(m-1)$. The same argument applies with $A(m)=a(m)-1$ and $B(m)=m-1-a(m)$, both points reading the steps of $b$. Now Proposition~\ref{prop:pinch} makes $A$ start one letter before $P_{K-1}$, at the step $b(2^{K-2})-b(2^{K-2}-1)=1$, and $B$ at the first letter of $P_{K-1}$. At the end, \eqref{eq:jac} at $t=-1$ gives $R(J(K+2)-1)=(J(K+2)-1)/2$, and since $J(K+2)=2J(K+1)-1$ both points stop one letter before the end of $P_{K-1}$. This is the second rule.
\end{proof}

So the arches are generated from $P_4=100$ by the two rules of Proposition~\ref{prop:interleave}.

\section{Heights of the arches}\label{sec:heights}

The arches of $\Qt$ are encoded in \cite{Clo1} by two families of binary words, which we denote by $\widetilde P_r$ and $\widetilde N_r$ to distinguish them from the words $P_K$. They are defined by $\widetilde P_0=001011$ and, for $r\ge 0$,
\begin{equation}\label{eq:Qlaws}
\widetilde N_r=I(\widetilde S_r,\widetilde P_r',1),\qquad \widetilde P_{r+1}=I(00\widetilde N_r1,0\widetilde N_r,0),
\end{equation}
where $\widetilde S_r$ is the word $\widetilde P_r$ without its first two letters. These are the laws (4) and (5) of \cite{Clo1}. By \cite[Lemmas 2.7, 2.8 and 2.10]{Clo1} the two interleavings exist for every $r$, the word $\widetilde P_r$ begins with $00$ and ends with $11$, and $\widetilde N_r$ ends with $1$. For a binary word $W$ we write $\overline W$ for the word obtained by exchanging the letters $0$ and $1$. The heights used in \cite{Clo1} count the letters $0$ minus the letters $1$, so they are the heights $h_{\overline{\widetilde P_r}}$ and $h_{\overline{\widetilde N_r}}$ in our convention. Let $2\lambda_r$ be the length of $\widetilde P_r$ and $V_r$ the maximum of $h_{\overline{\widetilde P_r}}$. We use the following results of \cite{Clo1}. The height $h_{\overline{\widetilde P_r}}$ vanishes at both ends and is positive in between \cite[Lemma 2.10]{Clo1}. The height $h_{\overline{\widetilde N_r}}$ is nonnegative except at the end, where it equals $-1$, and it is at most $2V_r-2$ \cite[Lemma 2.9]{Clo1}. The word $\widetilde P_r$ is invariant under reversal followed by the exchange of letters, as its core $\widetilde P_r$ without its first and last letters is \cite[Corollary 4.8]{Clo1}, and the first cut where $h_{\overline{\widetilde P_r}}$ reaches $V_r$ is $\lambda_r+1-V_r$ \cite[Theorem 8.4]{Clo1}. Finally,
\begin{equation}\label{eq:Vr}
V_r=2+\sum_{j=1}^{r}\binom{2j+1}{j}
\end{equation}
by \cite[Theorem 1.1(ii)]{Clo1}, and $V_r\sim\frac{8}{3\sqrt\pi}\,4^r/\sqrt r$ by \cite[Lemma 8.1]{Clo1}.

\begin{proposition}\label{prop:bridge}
For every $r\ge 0$ one has $P_{2r+5}=1\,\overline{\widetilde S_r}\,0$ and $P_{2r+6}=1\,\overline{\widetilde N_r}\,0$.
\end{proposition}

For instance $\widetilde S_0=1011$ and $\widetilde N_0=010011011$, which give $P_5=101000$ and $P_6=11011001000$.

\begin{proof}
We use two properties of the interleaving. The exchange of letters exchanges the roles of the two words, that is $\overline{I(X,Y,c)}=I(\overline Y,\overline X,\overline c)$. And if $Z=I(X,Y,c)$ ends with $0$, then $I(X0,Y,c)=Z0$, because the letter that follows a final $0$ is taken from the first word.

We argue by induction on $r$, the first identity being true for $r=0$. Suppose that $P_{2r+5}=1\overline{\widetilde S_r}0$. Then $P'_{2r+5}=1\overline{\widetilde S_r}$, and Proposition~\ref{prop:interleave} gives $P_{2r+6}=I(1\overline{\widetilde S_r},11\overline{\widetilde S_r},1)$. Its first two letters are taken from the second word, so that $P_{2r+6}=11\,I(1\overline{\widetilde S_r},\overline{\widetilde S_r},1)$. On the other hand $\widetilde P_r'=00\widetilde S_r'$, and the first law of \eqref{eq:Qlaws} gives
\[
\overline{\widetilde N_r}=I(11\overline{\widetilde S_r'},\overline{\widetilde S_r},0)=1\,I(1\overline{\widetilde S_r'},\overline{\widetilde S_r},1).
\]
The last interleaving ends with $0$ because $\widetilde N_r$ ends with $1$, and $1\overline{\widetilde S_r}=1\overline{\widetilde S_r'}\,0$ because $\widetilde P_r$ ends with $1$. The second property therefore gives $I(1\overline{\widetilde S_r},\overline{\widetilde S_r},1)=I(1\overline{\widetilde S_r'},\overline{\widetilde S_r},1)\,0$, and we obtain $P_{2r+6}=1\overline{\widetilde N_r}0$.

Now write $N=\widetilde N_r$. Proposition~\ref{prop:interleave} gives $P_{2r+7}=I(1\overline N0,1\overline N0,1)$. The second law of \eqref{eq:Qlaws} gives $\overline{\widetilde P_{r+1}}=I(1\overline N,11\overline N0,1)$, whose first letter is taken from the second word. Since $\widetilde P_{r+1}$ begins with $00$, this means that $I(1\overline N,1\overline N0,1)=1\overline{\widetilde S_{r+1}}$. This word ends with $0$ because $\widetilde P_{r+1}$ ends with $1$, and the second property gives $P_{2r+7}=1\overline{\widetilde S_{r+1}}0$, which completes the induction.
\end{proof}

The heights of the arches of $R$ are now read on the words of \cite{Clo1}.

\begin{proposition}\label{prop:heights}
Let $r\ge 0$. The maximum of $h_{2r+5}$ is $V_r-1$, and $h_{2r+5}(t)\ge 0$ for $0\le t\le|P_{2r+5}|-2$. The maximum of $h_{2r+6}$ is $2V_r-1$, it is attained only at $t=2\lambda_r-1$, and $h_{2r+6}(t)\ge 0$ for $0\le t\le|P_{2r+6}|-1$.
\end{proposition}

\begin{proof}
Write $W=\overline{\widetilde P_r}=11\overline{\widetilde S_r}$ and $g=h_W$. The invariance of $\widetilde P_r$ gives $g(2\lambda_r-x)=g(x)$. By Proposition~\ref{prop:bridge} the word $P_{2r+5}$ is $W$ without its first letter, followed by a letter $0$. Hence $h_{2r+5}(t)=g(t+1)-1$ for $0\le t\le 2\lambda_r-1$, and the last value of $h_{2r+5}$ is $-2$. As $|P_{2r+5}|=2\lambda_r$ and $g$ is positive inside, this proves the assertions on $h_{2r+5}$. In the same way $P_{2r+6}=1\overline{\widetilde N_r}0$ gives $h_{2r+6}(t)=1+h_{\overline{\widetilde N_r}}(t-1)$ for $1\le t\le|P_{2r+6}|-1$, and the results recalled above show that $h_{2r+6}(t)\ge 0$ for $t\le|P_{2r+6}|-1$ and that $h_{2r+6}\le 2V_r-1$.

It remains to see where $h_{\overline{\widetilde N_r}}$ reaches $2V_r-2$. By \eqref{eq:Qlaws} we have $\overline{\widetilde N_r}=I(W',\overline{\widetilde S_r},0)$. This interleaving reads $W'$ up to its first letter $1$, then $\overline{\widetilde S_r}$ up to its first letter $0$, then $W'$ up to its second letter $1$, and so on. We measure both reading positions as cuts of $W$, which shifts the positions in $\overline{\widetilde S_r}$ by $2$. As $W$ begins with $11$ and ends with $00$, the letters $1$ of $W'$ and the letters $0$ of $\overline{\widetilde S_r}$ are those of $W$. So the position in $W'$ stays at the cut just after the $k$-th letter $1$ of $W$ while $\overline{\widetilde S_r}$ is read up to the $k$-th letter $0$ of $W$. By the additivity of heights, $h_{\overline{\widetilde N_r}}$ equals $g(x)+g(y)-2$ when the two positions are $x$ and $y$, and it reaches $2V_r-2$ exactly when $g(x)=g(y)=V_r$. A cut where $g=V_r$ lies between a letter $1$ and a letter $0$ of $W$. Hence $x$ is the cut just after some letter $1$ of $W$, say the $k$-th one, and $y$ is a position reached while $\overline{\widetilde S_r}$ is read up to the $k$-th letter $0$. Among these positions only the cut just before the $k$-th letter $0$ can lie between a letter $1$ and a letter $0$, so $y$ is this cut, and the pair $(x,y)$ occurs at a single cut of $\overline{\widetilde N_r}$.

The reflection $x\mapsto 2\lambda_r-x$ preserves $g$ and sends the cut just after the $k$-th letter $1$ of $W$ to the cut just before its $(\lambda_r+1-k)$-th letter $0$. The first cut where $g=V_r$ is $\tau=\lambda_r+1-V_r$. It is preceded by $(\lambda_r+1)/2$ letters $1$, since $g(\tau)=V_r$, so it is the cut just after the $((\lambda_r+1)/2)$-th letter $1$. Consequently the cut just after the $k$-th letter $1$ can be at height $V_r$ only if $k\ge(\lambda_r+1)/2$, and by reflection the cut just before the $k$-th letter $0$ only if $\lambda_r+1-k\ge(\lambda_r+1)/2$. This leaves $k=(\lambda_r+1)/2$, for which the two cuts are $\tau$ and $2\lambda_r-\tau$, both at height $V_r$. Therefore $h_{\overline{\widetilde N_r}}$ reaches $2V_r-2$ at a single cut. The numbers of letters read there in $W'$ and in $\overline{\widetilde S_r}$ are $\tau$ and $2\lambda_r-\tau-2$, so this cut is $2\lambda_r-2$, and the maximum of $h_{2r+6}$ is attained only at $t=2\lambda_r-1$.
\end{proof}

\begin{proof}[Proof of Theorem~\ref{thm:main}(ii) and (iii)]
Since $J(K+2)=2^K+J(K)$, the word $P_K$ has $(J(K)+1)/2$ letters. On the positive arch $[2^K,J(K+2)]$ the relations between $E$ and $h_K$ given in Section~\ref{sec:arches} use the cuts $t\le|P_K|-1$, and only the cuts $t\le|P_K|-2$ at the even points when $K$ is odd. Let $K=2r+5$ with $r\ge 0$. By Proposition~\ref{prop:heights}, $E$ is at least $1$ at the odd points of the arch and at least $2$ at its even points, except $E(2^K)=0$ and $E(J(K+2))=-1$, and the maximum of $E$ on the arch is $2(V_r-1)+2=2V_r$. Let $K=2r+6$. Then $E\ge 0$ on the arch, and its maximum is $2(2V_r-1)+1=4V_r-1$. As $\binom21=2$ and $\binom{2j+2}{j+1}=2\binom{2j+1}{j}$, \eqref{eq:Vr} gives
\[
2V_r=2+\sum_{j=1}^{r+1}\binom{2j}{j}=M(2r+5),
\]
and then $4V_r-1=M(2r+6)$. For $K=3$ and $K=4$ the positive arches are $[8,11]$ and $[16,21]$, on which $E$ takes the values $0,1,2,-1$ and $0,1,2,3,0,1$. So for every $K\ge 3$ the maximum of $E$ on the positive arch is $M(K)$, and $E\ge -1$ there.

By \eqref{eq:refl} at $K+1$, and since $2^{K+1}-J(K+1)=J(K+2)$, the values of $E$ on the negative arch $[J(K+2),2^{K+1}]$ are the opposites of its values on the positive arch of $K+1$. They lie between $-M(K+1)$ and $1$, and $-M(K+1)$ is attained. As $M(K)\ge 2$, this proves (ii).

The asymptotic formula for $V_r$ gives $M(K)\sim 2^K/(3\sqrt{2\pi K})$ for $K$ odd, and then for $K$ even. By (ii), $|E(n)|\le M(K+1)$ for $2^K\le n\le 2^{K+1}$, so that $E(n)=O(n/\sqrt{\log n})$. On the other hand $E(n)=M(K)$ for some $n$ in this range, and $E(n)\sqrt{\log n}/n$ is then bounded below by a positive constant. This proves (iii).
\end{proof}

\begin{remark}
For even $K\ge 4$ the maximum $M(K)$ is attained only at $2^K+J(K-1)$. For $K=4$ this is seen above, and for $K=2r+6$ it follows from Proposition~\ref{prop:heights}, since $2\lambda_r=|P_{2r+5}|=(J(2r+5)+1)/2$. For odd $K$ the maximum is attained at several points. By \cite[Theorem 8.4]{Clo1} and the reflection, the first and the last ones are $2^K+(J(K)+1)/2\mp(M(K)-2)$. Computations for $K\le 28$ show that the maximum is attained exactly at the $2^{(K-3)/2}$ points
\[
2^K+\frac{J(K)+1}{2}+\sum_{j=1}^{(K-3)/2}\varepsilon_j\binom{2j}{j}\qquad(\varepsilon_j=\pm 1),
\]
which form a set of Cantor type.
\end{remark}

Finally, the arches have a Gaussian shape. The normalized heights of the words $\widetilde P_r$ and $\widetilde N_r$ converge uniformly to a Gaussian profile \cite[Theorem 8.10]{Clo1}. Mantovanelli proved the same result by another method for the elementary words of his odd-arch family of perturbed $Q$-recursions, among which $\widetilde P_r$ and $0\widetilde N_r$ appear as $A_{2r+4}$ and $A_{2r+5}$ \cite[Theorem 4.1 and (9.1)]{Mant2}. Let $I=\varphi\circ\Phi^{-1}$, where $\varphi$ and $\Phi$ are the density and the distribution function of the standard normal law, and let $G(\theta)=\frac13 I(3\theta)$ for $0\le\theta\le 1/3$ and $G(\theta)=-\frac23 I\bigl((3\theta-1)/2\bigr)$ for $1/3\le\theta\le 1$.

\begin{proposition}\label{prop:profile}
As $K\to\infty$ one has
\[
E\bigl(\lfloor 2^K(1+\theta)\rfloor\bigr)=\bigl(G(\theta)+o(1)\bigr)\frac{2^K}{\sqrt K}
\]
uniformly in $\theta\in[0,1]$.
\end{proposition}

\begin{proof}
Put $g(x)=\sqrt{2\pi}\,I(x)=\exp\bigl(-\Phi^{-1}(x)^2/2\bigr)$ for $0<x<1$ and $g(0)=g(1)=0$. By \cite[Theorem 8.10]{Clo1}, or by \cite[Theorem 4.1 and (9.1)]{Mant2} with the asymptotic formula for $V_r$, the ratios $h_{\overline{\widetilde P_r}}(\lfloor 2\lambda_r x\rfloor)/V_r$ and $h_{\overline{\widetilde N_r}}(\lfloor |\widetilde N_r|x\rfloor)/(2V_r)$ tend to $g(x)$ uniformly in $x\in[0,1]$. By Proposition~\ref{prop:bridge} and the proof of Proposition~\ref{prop:heights}, $h_{2r+5}(t)=h_{\overline{\widetilde P_r}}(t+1)-1$ and $h_{2r+6}(t)=1+h_{\overline{\widetilde N_r}}(t-1)$. Heights move by one at each letter and $g$ is uniformly continuous, so $h_K(\lfloor |P_K|x\rfloor)=\frac12M(K)\bigl(g(x)+o(1)\bigr)$ uniformly in $x\in[0,1]$, since $M(2r+5)=2V_r$ and $M(2r+6)=4V_r-1$. The relations between $E$ and $h_K$ in Section~\ref{sec:arches}, with $|P_K|=(J(K)+1)/2$ and $J(K)=2^K/3+O(1)$, turn this into
\[
E\bigl(\lfloor 2^K(1+x/3)\rfloor\bigr)=M(K)\bigl(g(x)+o(1)\bigr)
\]
uniformly in $x\in[0,1]$. As $M(K)\sim 2^K/(3\sqrt{2\pi K})$ and $g(x)/(3\sqrt{2\pi})=G(x/3)$, this proves the proposition for $0\le\theta\le 1/3$. For $1/3\le\theta\le 1$, let $n=\lfloor 2^K(1+\theta)\rfloor$ and $s=2^{K+1}-n$, so that $s=2^{K+1}(1-\theta)/2+O(1)$ and $s\le J(K+1)+1$. By \eqref{eq:refl} at $K+1$ and the first case at $K+1$,
\[
E(n)=-E(2^{K+1}+s)=-\Bigl(G\bigl(\tfrac{1-\theta}{2}\bigr)+o(1)\Bigr)\frac{2^{K+1}}{\sqrt{K+1}}.
\]
Since $I(1-y)=I(y)$, one has $-2G\bigl((1-\theta)/2\bigr)=-\frac23 I\bigl(3(1-\theta)/2\bigr)=G(\theta)$, and the proof is complete.
\end{proof}

\begin{figure}[ht]
\centering
\includegraphics[width=\textwidth]{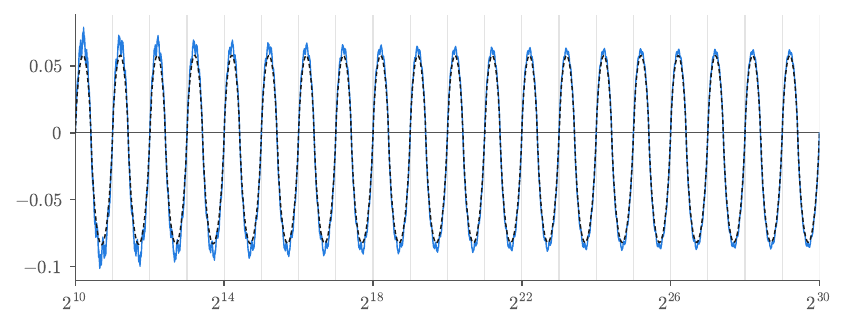}
\caption{The normalized difference $(R(n)/n-1/2)\sqrt{\log_2 n}$ for $2^{10}\le n\le 2^{30}$, with $n$ on a logarithmic scale and the range of the values shown for each small interval of $\log_2 n$, and the limit given by Proposition~\ref{prop:profile} (dashed).}\label{fig:profile}
\end{figure}

The maximum of $G$ is $1/(3\sqrt{2\pi})$, in accordance with Theorem~\ref{thm:main}(ii), and the second lobe of $G$ is the image of the first one under \eqref{eq:refl}. In terms of $R$ the proposition says that $(R(n)/n-1/2)\sqrt{\log_2 n}$ is close to the function $G(\theta)/(2(1+\theta))$, where $n=2^K(1+\theta)$, which is periodic in $\log_2 n$. Figure~\ref{fig:profile} compares the two.

\begin{proof}[Proof of Theorem~\ref{thm:main}(iv)]
Let $n=\lfloor 2^K(1+\theta)\rfloor$ with $0\le\theta<1$. Then $\log_2 n=K+O(1)$, and Proposition~\ref{prop:profile} gives
\[
\Bigl(\frac{R(n)}{n}-\frac12\Bigr)\sqrt{\log_2 n}=\frac{E(n)\sqrt{\log_2 n}}{2n}=\frac{G(\theta)}{2(1+\theta)}+o(1)
\]
uniformly in $\theta$. Hence the limsup is the maximum of $G(\theta)/(2(1+\theta))$ on $[0,1]$, and the liminf is its minimum. The maximum lies in $[0,1/3]$, where $G\ge 0$. As $I$ is symmetric around $1/2$ and $1/(1+\theta)$ decreases, it is reached with $3\theta\le 1/2$, and we write $3\theta=\Phi(-z)$ with $z\ge 0$. Then $I(3\theta)=\varphi(z)$, and the function becomes $\varphi(z)/\bigl(2(3+\Phi(-z))\bigr)$. Its logarithmic derivative has the sign of $\varphi(z)-z(3+\Phi(-z))$. The function $z(3+\Phi(-z))-\varphi(z)$ has the derivative $3+\Phi(-z)>0$, is negative at $0$ and tends to $+\infty$, so it has a single positive zero $z_+$, where the maximum is reached and equals $z_+/2$. The minimum lies in $[1/3,1]$. Writing $y=(3\theta-1)/2$, the function becomes $-I(y)/\bigl(2(2+y)\bigr)$, and the same argument with $y=\Phi(-z)$ shows that its minimum is $-z_-/2$.
\end{proof}

\section{Back to Pinn's sequence}\label{sec:pinn}

Pinn's sequence $D$ and the sequence $R$ obey the same recurrence and differ only by their initial words, yet the arguments of this paper do not apply to $D$. They all rest on Proposition~\ref{prop:structure}, which fails for $D$ from the start. The steps $D(n)-D(n-1)$ take large values of both signs, more than $200000$ distinct values for $n\le 2^{22}$, so that the bisections of $D$ are not slow and Lemma~\ref{lem:fit} has no analogue.

The two sequences also differ near the powers of $2$. By Proposition~\ref{prop:pinch} the error of $R$ follows the line $E=t$ on both sides of $2^K$. For $D$ one finds instead $D(2^K+t)=2^{K-1}$ for $-K+3\le t\le K-1$ and $5\le K\le 29$, so that $2D(n)-n$ follows the line $-t$ on a frozen zone of length about $2K$. Conway's sequence mixes the two behaviours. It is constant just before $2^K$ and grows with slope $1$ just after it, so that its error $2c(n)-n$ follows $|t|$. Beyond the frozen zone the fluctuations of $D$ are chaotic, while those of $R$ obey the exact rules of Sections~\ref{sec:arches} and~\ref{sec:heights}.

Pinn observed that borrowing the first generations from Conway's sequence reduces the chaos of \eqref{eq:pinn}. The initial word $1,2,1$ plays the same role and removes the chaos entirely. Whether $D(n)$ is defined for every $n$ and whether $D(n)/n\to 1/2$ remain open.

\section*{AI disclosure}

Claude Opus 5.5 (Anthropic) was used to explore ways of regularizing Pinn's sequence, by adding a term to the recurrence or by changing the initial values. Once the initial word $1,2,1$ was found, the techniques developed in the author's previous papers \cite{Clo1,Clo2} made it possible to prove the results of this paper.

\bigskip
\hrule
\bigskip

\noindent 2020 {\it Mathematics Subject Classification}:
Primary 11B37; Secondary 05A10, 11B39, 68R15.

\noindent \emph{Keywords: } nested recurrence, meta-Fibonacci sequence, Conway sequence, Hofstadter sequence, Pinn sequence, Jacobsthal number, central binomial coefficient, interleaving of binary words.

\bigskip
\hrule
\bigskip

\noindent (Concerned with sequences
\seqnum{A001045}, \seqnum{A004001}, \seqnum{A005185}, \seqnum{A006134}, \seqnum{A055748}, and \seqnum{A394051}.)

\bigskip
\hrule
\bigskip


\begin{thebibliography}{99}

\bibitem{Clo1}
B. Cloitre, The Mantovanelli--Hofstadter sequence, preprint, 2026, \href{https://arxiv.org/abs/2604.06237}{arXiv:2604.06237}.

\bibitem{Clo2}
B. Cloitre, Perturbing the Conway sequence, preprint, 2026, \href{https://arxiv.org/abs/2610.29631}{arXiv:2610.29631}.

\bibitem{Hof}
D. R. Hofstadter, {\it G\"odel, Escher, Bach: An Eternal Golden Braid}, Basic Books, 1979.

\bibitem{KV}
T. Kubo and R. Vakil, On Conway's recursive sequence, {\it Discrete Math.} {\bf 152} (1996), 225--252.

\bibitem{Mal}
C. L. Mallows, Conway's challenge sequence, {\it Amer. Math. Monthly} {\bf 98} (1991), 5--20.

\bibitem{Mant1}
M. Mantovanelli, A dyadic frequency law for a perturbed Hofstadter $Q$-recursion, preprint, 2026, \href{https://arxiv.org/abs/2603.16111}{arXiv:2603.16111}.

\bibitem{Mant2}
M. Mantovanelli, An odd-arch family of perturbed Hofstadter $Q$-recursions: Gaussian profiles and exact frequency laws, preprint, 2026, \href{https://arxiv.org/abs/2611.01453}{arXiv:2611.01453}.

\bibitem{PinnQ}
K. Pinn, Order and chaos in Hofstadter's $Q(n)$ sequence, {\it Complexity} {\bf 4} (1999), 41--46.

\bibitem{Pinn}
K. Pinn, A chaotic cousin of Conway's recursive sequence, {\it Experiment. Math.} {\bf 9} (2000), 55--66.

\bibitem{OEIS}
N. J. A. Sloane et al., The On-Line Encyclopedia of Integer Sequences, \url{https://oeis.org}.

\end{thebibliography}
\end{document}